\documentclass[11pt]{amsart}

\usepackage[a4paper,margin=2.5cm]{geometry}
\usepackage[T1]{fontenc}
\usepackage{mathrsfs}
\usepackage{amsmath,amssymb,amsthm}
\usepackage{booktabs}
\usepackage{cite}
\usepackage[hidelinks]{hyperref}
\hypersetup{colorlinks=true, linkcolor=black, citecolor=black, urlcolor=blue}

\newtheorem{thm}{Theorem}[section]
\newtheorem{prop}[thm]{Proposition}
\newtheorem{lem}[thm]{Lemma}

\theoremstyle{definition}

\newtheorem{remark}[thm]{Remark}

\newcommand{\Leh}{\mathscr{L}}

\begin{document}

\title[Complete solutions of $x^2+3^a11^b17^c=2^\delta y^n$]{Complete solutions of the Lebesgue--Ramanujan--Nagell equation $x^2+3^a11^b17^c=2^\delta y^n$}

\author{Mustafa Aydın}
\address{Department of Mathematics, Yildiz Technical University, Istanbul 34210, Türkiye}
\email{mustafaaydin86@gmail.com}

\author{Murat Alan}
\address{Department of Mathematics, Yildiz Technical University, Istanbul 34210, Türkiye}
\email{alan@yildiz.edu.tr}


\begin{abstract}
In this paper, we completely determine all integer solutions to the Diophantine equation
\[
x^2+3^a 11^b 17^c =\lambda y^n,
\]
where $\lambda=2^\delta$, $x,y\geq 1$, $a,b,c, \delta \geq 0$, $n\geq 3$, and $\gcd(x,y)=1$. Our approach combines the Primitive Divisor Theorem for Lehmer sequences due to Bilu, Hanrot, and Voutier with factorizations in rings of algebraic integers, elementary congruence arguments, and computational methods involving elliptic curves.
\end{abstract}

\maketitle

\section{Introduction}\label{S1}
The investigation of exponential Diophantine equations of the form
\[
x^2+D=y^n, \qquad x,y\geq1,\; n\geq3,
\]
has a long history dating back to the nineteenth century. One of the earliest milestones in the study of exponential Diophantine equations dates back to 1850, when Lebesgue \cite{Leb} proved that the equation
\[
x^{m}-y^{2}=1,\qquad m\ge2,
\]
has no nontrivial integer solutions.
In 1913, Ramanujan conjectured that the equation
\[
x^{2}+7=2^{n}
\]
has only the solutions
\[
(n,x)=(3,\pm1),\ (4,\pm3),\ (5,\pm5),\ (7,\pm11),\ (15,\pm181);
\]
equivalently, the only triangular Mersenne numbers are $0,1,3,15$ and $4095$. Nagell \cite{Nagell} confirmed this conjecture in 1948; an English version of his proof appeared in \cite{Nagell61}.

Since then, the equation $x^2+D=y^n$ has been studied for many values of $D$. Cohn \cite{Cohn93a} solved it for $77$ values of $D$ in the range $1\le D\le 100$, and Bugeaud, Mignotte and Siksek \cite{BMS} completed its resolution for all $1\le D\le 100$, combining linear forms in logarithms with the modular approach. These developments revealed deep connections between exponential Diophantine equations and algebraic number theory, thereby motivating numerous further generalizations. For a comprehensive overview of the subject, we refer the reader to the surveys \cite{BP14,LeSoydan20} and the references therein.

One natural direction in the study of the classical equation is to replace the constant $D$ by prime powers or products of primes, thereby obtaining families of equations of the form
\begin{equation}\label{eqi1}
x^2+d^m=\lambda y^n,\qquad x,y\geq 1,\ m\geq 0,\ n\geq 3,
\end{equation}
where $d \geq 1$ is an integer and $\lambda \in \{1,2,4\}$. This equation has attracted considerable attention in number theory, with numerous studies addressing the existence and characterization of integer solutions $(x, y, m, n)$ of \eqref{eqi1} for specific parameter choices. For instance, several authors have investigated equation \eqref{eqi1} for specific values of $\lambda$: see \cite{AZ,AA23,Kore,Arif,AtB,Cangul13,Cohn03,Godinho16,Su,Pan} when $\lambda=1$; \cite{Fadwa,Hu} when $\lambda=2$; \cite{Sanjay,Kalyan,FL} when $\lambda=4$. Furthermore, more general Diophantine equations of the form \eqref{eqi1} have also been studied; see, for example, \cite{2025,imvl,azizh,Sevi,Yann,KC,MLe,GLe,ka,azizler}. In recent years, various researchers have investigated the following generalization of equation \eqref{eqi1}:
\begin{equation}\label{eqi2}
x^2 + r_1^{\beta_1} \cdots r_l^{\beta_l}=\lambda y^n,\qquad x,y\geq 1,\ \gcd(x,y)=1,\ \beta_i\geq 0,\ l\geq2,\ n\geq 3,
\end{equation}
where $\lambda \in \{1,2\}$ and $r_1, r_2, \dots, r_l$ are distinct primes. Recent contributions include \cite{Abu,BP14,CHS,Luca09,Pink07,Zhu15} for $\lambda=1$; \cite{Ist,KAZ} for $\lambda=2$.
In particular, Baruah, Das and Hoque \cite{azizh} and Chakraborty and Hoque \cite{ka} determined all solutions of $x^2+5^a13^b17^c=2^\delta y^n$ and of $x^2+17^k41^\ell 59^m=2^\delta y^n$, respectively.
In this paper, we continue the study of integer solutions of a particular case of \eqref{eqi2} for $\lambda=2^\delta$, where $\delta\geq 0$ is an integer. More precisely, we consider the Diophantine equation
\[
x^2+3^a 11^b 17^c =2^\delta y^n,\qquad x,y\geq 1,\ \gcd(x,y)=1,\ a,b,c, \delta\geq 0,\ n\geq 3.
\]
Some special cases of this equation are already known: for $\delta=0$, the cases $c=0$, $b=0$ and $a=0$ are contained in \cite{Cangul13}, \cite{Godinho16} and \cite{BP14}, respectively.

A new feature of the present equation is that, for $n=3$, the computation of $S$-integral points on the associated Mordell curves could not be completed for twenty-one of these curves. We treat these curves by a factorization argument in imaginary quadratic fields combined with a $p$-adic analysis of the resulting cubic equations (Lemmas~\ref{lem:2adic}--\ref{lem:vstruct} and Proposition~\ref{prop:lambda4}).

We first reduce to $\delta\le 2$. Since $3\equiv 11\equiv 3$ and $17\equiv 1\pmod 8$, we have $3^a11^b17^c\equiv 3^{a+b}\in\{1,3\}\pmod 8$; hence, if $x$ is odd, the left-hand side is congruent to $2$ or $4$ modulo $8$, so that its $2$-adic valuation is $1$ or $2$. If $\delta\ge1$, then $x$ is odd, and therefore $\delta+n\,\nu_2(y)\in\{1,2\}$, which forces $2\nmid y$ and $\delta\le 2$. If $\delta=0$ and $y$ is even, then $x$ is odd because $\gcd(x,y)=1$, while $8\mid y^n$, again a contradiction. Hence the equation has no solutions if $\delta\geq 3$ or $2\mid y$.
Therefore, we restrict our attention to the cases $\delta \in \{0,1,2\}$, namely $\lambda\in \{1,2, 4\}$ and $2\nmid y $. If $y=1$, then the equation reduces to $x^2+3^a 11^b 17^c =\lambda$, which has only the trivial solutions $(x,y,a,b,c,\lambda)=(1,1,0,0,0,2)$ and $(x,y,a,b,c,\lambda)=(1,1,1,0,0,4)$ for all $n\geq 3$. Hence, we consider the equation
\begin{equation}\label{eqn1}
x^2+3^a 11^b 17^c =\lambda y^n,\qquad x,y\geq 1,\ \gcd(x,y)=1,\ a,b,c\geq 0,\ n\geq 3,
\end{equation}
where $\lambda\in \{1,2, 4\}$. The main result of this paper is the complete determination of all integer solutions to \eqref{eqn1}. In particular, we prove the following theorem.

\begin{thm} \label{thm}
The equation \eqref{eqn1} has no integer solutions, except for the following:
\begin{itemize}
\item  If $n=3$, all solutions are listed in Table \ref{tab1} and Table \ref{tab2}.
\item  If $n=4$, all solutions are displayed in Table \ref{tab3}.
\item  If $n=5$, $(x,y,a,b,c,\lambda) = (79,5,2,0,0,2), (31,3,0,1,0,4)$.
\item The trivial solutions $(x,y,a,b,c,\lambda)=(1,1,0,0,0,2)$ and $(1,1,1,0,0,4)$ for all $n \geq 3$, arising from the facts that $1^2+1=2 \cdot 1^n$ and $1^2+3=4 \cdot 1^n$, respectively.
\end{itemize}
\end{thm}

For $a=0$ and $\lambda=1$, Theorem~\ref{thm} recovers the result of B\'erczes and Pink \cite[Theorem~3.1]{BP14} on the equation $x^2+11^b17^c=y^n$: the eight solutions listed there are exactly the entries of Tables~\ref{tab1} and \ref{tab3} with $a=0$ and $\lambda=1$.

For the proof of Theorem \ref{thm}, we study \eqref{eqn1} separately according to the cases $n=3$, $n=4$ and $n \geq 5$ prime. In the case $n=3$, we transform \eqref{eqn1} into certain elliptic curves and we determine all their $\{3,11,17\}$-integral points. Recall that, if $S$ is a finite set of prime numbers, then an $S$-integer is a rational number $r/s$ with coprime integers $r$ and $s>0$ such that all prime divisors of $s$ belong to $S$. In the case $n=4$, we follow the same technique and transform \eqref{eqn1} into some quartic curves and we determine their $S$-integral points where $S=\{3,11,17\}$. For the case where $n\geq5$ is prime, we use the primitive divisor theorem for Lehmer sequences due to Bilu, Hanrot and Voutier \cite{Bilu}; this reduces the problem to the tables of exceptional Lehmer pairs in \cite{Bilu,Voutier25} and to finitely many quartic curves of genus one. We use the software \texttt{Magma} \cite{Magma} to compute the $S$-integral points of the resulting curves. In most cases, \texttt{Magma} successfully determines these points. However, for twenty-one of the elliptic curves arising for $n=3$ the computation could not be completed. In these exceptional cases, we use a factorization argument in $\mathbb{Q}(\sqrt{-d})$ together with congruence arguments; only one branch requires a further computation, namely the integral points on a single fixed Mordell curve.

\section{Preliminaries}\label{S2}
We begin with the following lemma, which is a variant of \cite[Corollary~3.1]{Yuan}. We include a complete proof, because for $\lambda=1$ the formulation in \cite[Corollary~3.1]{Yuan} does not cover case~(ii).

\begin{lem}\label{lemYU}
Let $d$ be a positive square-free integer, let $h(-d)$ be the class number of $K=\mathbb{Q}(\sqrt{-d})$, and let $n\geq 3$ be an odd integer with $\gcd(n,h(-d))=1$; if $d=3$, assume moreover that $3\nmid n$. Let $\lambda\in\{1,2,4\}$, and let $X,Y,Z$ be positive integers with $Z$ odd such that
\[
X^2+dY^2=\lambda Z^n,\qquad \gcd(X,dY)=1.
\]
Then there exist $\varepsilon_1,\varepsilon_2\in\{\pm1\}$ and positive integers $u,v$ with $\gcd(u,dv)=1$ such that one of the following holds:
\begin{itemize}
\item[(i)] $u^2+dv^2=\lambda Z$ and
\[
\frac{X+Y\sqrt{-d}}{\sqrt{\lambda}}=\varepsilon_1\left(\frac{u+\varepsilon_2 v\sqrt{-d}}{\sqrt{\lambda}}\right)^n;
\]
\item[(ii)] $\lambda=1$, $d\equiv 3\pmod 8$, $3\mid n$, the integers $u$ and $v$ are odd, $u^2+dv^2=4Z$ and
\[
X+Y\sqrt{-d}=\varepsilon_1\left(\frac{u+\varepsilon_2 v\sqrt{-d}}{2}\right)^n.
\]
\end{itemize}
Moreover, in case~(i) with $\lambda\in\{2,4\}$ the integers $u$ and $v$ are odd.
\end{lem}

\begin{proof}
Let $\mathcal{O}_K$ be the ring of integers of $K$. Its unit group has order $2$, $4$ or $6$; since $n$ is odd, and $3\nmid n$ if $d=3$, every unit is an $n$-th power, and $-1=(-1)^n$.

If $\lambda\in\{2,4\}$, then $d$ is odd. Indeed, if $d$ were even, the condition $\gcd(X,dY)=1$ would force $X$ to be odd, whereas $X^2+dY^2=\lambda Z^n$ is even. Consequently $X\equiv Y\pmod 2$, and since $X$ and $Y$ are not both even, they are both odd.

First let $\lambda\in\{1,4\}$ and put $\gamma=(X+Y\sqrt{-d})/\sqrt{\lambda}$. If $\lambda=4$, then $X$ and $Y$ are odd, so $X^2+dY^2\equiv 0\pmod 4$ forces $d\equiv 3\pmod 4$. Hence $\gamma\in\mathcal{O}_K$ in both cases. A prime ideal dividing both $\gamma$ and $\overline{\gamma}$ divides $\gamma\overline{\gamma}=Z^n$, so it lies above an odd prime $q$; it also divides $\gamma+\overline{\gamma}=2X/\sqrt{\lambda}$ and $\gamma-\overline{\gamma}=2Y\sqrt{-d}/\sqrt{\lambda}$, whence $q\mid X$ and $q\mid dY^2$, contradicting $\gcd(X,dY)=1$. Thus $(\gamma)=\mathfrak{a}^n$ for some ideal $\mathfrak{a}$, and since $\gcd(n,h(-d))=1$, we have $\mathfrak{a}=(\theta)$ for some $\theta\in\mathcal{O}_K$. Absorbing the unit, $\gamma=\pm\theta^n$ and $\theta\overline{\theta}=Z$. Write $\theta=(u'+v'\sqrt{-d})/2$ with integers $u'\equiv v'\pmod 2$, where $u',v'$ are even if $d\not\equiv 3\pmod 4$; note that $u'v'\neq0$, since $X,Y\ge1$.

If $\lambda=4$, then $\gamma\notin\mathbb{Z}[\sqrt{-d}]$ because $X$ and $Y$ are odd, so $\theta\notin\mathbb{Z}[\sqrt{-d}]$; thus $u',v'$ are odd, and case~(i) holds with $(u,v)=(|u'|,|v'|)$. If $\lambda=1$ and $\theta\in\mathbb{Z}[\sqrt{-d}]$, then case~(i) holds with $(u,v)=(|u'|/2,|v'|/2)$. Finally, let $\lambda=1$ and $\theta\notin\mathbb{Z}[\sqrt{-d}]$. Then $d\equiv 3\pmod 4$, the integers $u',v'$ are odd and $u'^2+dv'^2=4Z\equiv 4\pmod 8$, whence $d\equiv 3\pmod 8$. In this case $2$ is inert in $K$, $\mathcal{O}_K/2\mathcal{O}_K\cong\mathbb{F}_4$ and $\mathbb{Z}[\sqrt{-d}]=\mathbb{Z}+2\mathcal{O}_K$. The image of $\theta$ in $\mathbb{F}_4^{*}$ does not lie in $\mathbb{F}_2^{*}=\{1\}$, so it has order $3$. Since $\theta^n=\pm\gamma\in\mathbb{Z}[\sqrt{-d}]$, the image of $\theta^n$ is $1$, and hence $3\mid n$. This is case~(ii) with $(u,v)=(|u'|,|v'|)$.

Now let $\lambda=2$. Then $X$ and $Y$ are odd, so $1+d\equiv X^2+dY^2\equiv 2\pmod 4$, i.e., $d\equiv 1\pmod 4$. Hence $\mathcal{O}_K=\mathbb{Z}[\sqrt{-d}]$ and $(2)=\mathfrak{p}^2$ for a prime ideal $\mathfrak{p}$. Put $\gamma=X+Y\sqrt{-d}$. As above, $\mathfrak{p}$ is the only prime ideal that can divide both $\gamma$ and $\overline{\gamma}$, and $\mathfrak{p}$ divides $\gamma$ exactly once, since $\gamma\overline{\gamma}=2Z^n$ with $Z$ odd. Hence $(\gamma)=\mathfrak{p}\,\mathfrak{a}^n$ and $(\mathfrak{p}\mathfrak{a})^n=(2^{(n-1)/2}\gamma)$. Since $\gcd(n,h(-d))=1$, the principality of $(\mathfrak{p}\mathfrak{a})^n$ implies that $\mathfrak{p}\mathfrak{a}$ is principal. Absorbing the unit as above, we may choose its generator $\theta=u'+v'\sqrt{-d}$ so that $2^{(n-1)/2}\gamma=\pm\theta^n$; then $u'^2+dv'^2=2Z$. Dividing by $2^{n/2}$ gives case~(i) with $(u,v)=(|u'|,|v'|)$; here $u,v$ are odd because $u^2+dv^2=2Z\equiv 2\pmod 4$.

It remains to show $\gcd(u,dv)=1$. An odd prime $q$ dividing $u$ and $v$ would divide $\theta$, hence $\gamma$, hence $X$ and $Y$. If an odd prime $q$ divides $u$ and $d$, then the prime ideal above $q$ divides $\sqrt{-d}$ and $u$, hence $\theta$ and $\gamma$, so that $q\mid X$, contradicting $\gcd(X,dY)=1$. Finally, $2$ does not divide both $u$ and $dv$: in case~(i) with $\lambda=1$ we have $u^2+dv^2=Z$ odd, and in the remaining cases $u$ is odd.
\end{proof}

Let $\alpha$ and $\beta$ be algebraic integers such that $(\alpha + \beta)^2$ and $\alpha\beta$ are non-zero coprime rational integers and $\alpha/\beta$ is not a root of unity. Then the pair $(\alpha, \beta)$ is called a \textit{Lehmer pair}. Two Lehmer pairs $(\alpha_1, \beta_1)$ and $(\alpha_2, \beta_2)$ are said to be equivalent if $\alpha_1/\alpha_2=\beta_1/\beta_2\in\{\pm 1, \pm\sqrt{-1}\}$. For any Lehmer pair $(\alpha, \beta)$, the Lehmer sequence is defined by
\[
\Leh_n(\alpha, \beta)=\begin{cases}
\dfrac{\alpha^n-\beta^n}{\alpha-\beta} & \text{ if } 2 \nmid n, \\[2mm]
\dfrac{\alpha^n-\beta^n}{\alpha^2-\beta^2} & \text{ if } 2\mid n.
\end{cases}
\]
A prime divisor $q$ of $\Leh_n(\alpha, \beta)$ is called a \textit{primitive divisor} if it does not divide
\[
(\alpha^2-\beta^2)^2\,\Leh_1(\alpha, \beta) \Leh_2(\alpha, \beta) \cdots \Leh_{n-1}(\alpha, \beta).
\]
We call $(A,B)=\left( (\alpha+\beta)^2, (\alpha-\beta)^2\right)$ the \textit{parameters} of the Lehmer pair $(\alpha, \beta)$. Equivalent Lehmer pairs have parameters $(A,B)$ or $(-A,-B)$. Throughout, $F_m$ and $L_m$ denote the $m$-th Fibonacci and Lucas numbers, respectively; for negative indices we use $L_{-m}=(-1)^mL_m$ $(m\ge0)$, so that $L_{-1}=-1$ and $L_{-2}=3$. The following result, extracted from Bilu, Hanrot, and Voutier \cite[Theorem 1.4 and Tables 2, 4]{Bilu}, together with \cite[Theorem~1]{Voutier25} for $p=5$, describes all exceptional cases where Lehmer numbers lack primitive divisors.

\begin{lem}\label{lemBH}
Let $p$ be a prime number with $p>13$. Then, for any Lehmer pair $(\alpha,\beta)$, the Lehmer number $\Leh_p(\alpha,\beta)$ possesses a primitive divisor. Furthermore, if $5 \leq p \leq 13$ and $\Leh_p(\alpha,\beta)$ lacks a primitive divisor, then $p\in\{5,7,13\}$ and, up to equivalence, the parameters $(A,B)$ of $(\alpha,\beta)$ are as follows:
\begin{itemize}
\item[(i)] for $p=5$, either $(A,B)=(F_{m+2\sigma}, F_{m+2\sigma}-4F_m)$ with $m \geq 3$, $\sigma \in \{\pm 1 \}$, or $(A,B)=(L_{m+2\sigma}, L_{m+2\sigma}-4L_m)$ with $m\geq 0$, $m \neq 1$, $\sigma \in \{\pm 1 \}$, or $(A,B)=(1,5)$;
\item[(ii)] for $p=7$, $(A, B)\in\{(1,-7), (1, -19), (3, -5), (5, -7), (13, -3), (14, -22)\}$;
\item[(iii)] for $p=13$, the only possible pair is $(A, B)=(1,-7)$.
\end{itemize}
In particular, for $p=11$ every Lehmer number $\Leh_{11}(\alpha,\beta)$ has a primitive divisor.
\end{lem}

The following lemma is a classical result due to Lehmer \cite{Lehmer} and Ward \cite{Morgan}, concerning the properties of primitive prime divisors in Lehmer sequences. We state it only in the form needed below.

\begin{lem}\label{lemLE}
Let $p$ be an odd prime, let $(\alpha,\beta)$ be a Lehmer pair and put $\Delta=(\alpha^2-\beta^2)^2$. If $q$ is an odd primitive prime divisor of $\Leh_p(\alpha, \beta)$, then
\[
q\equiv \left(\frac{\Delta}{q}\right)\pmod p,
\]
where $\left(\frac{\cdot}{q}\right)$ denotes the Legendre symbol. In particular, $q\equiv \pm 1 \pmod{p}$.
\end{lem}

\begin{remark}\label{rem:two}
If $\alpha\beta$ is odd, then $2$ is not a primitive divisor of $\Leh_n(\alpha,\beta)$ for any $n\ge 4$. Indeed, if $2\mid \Delta$ there is nothing to prove. Otherwise $A=(\alpha+\beta)^2$ is odd, since $\Delta=AB$, and then $\Leh_3(\alpha,\beta)=\alpha^2+\alpha\beta+\beta^2=A-\alpha\beta$ is even.
\end{remark}

We will also make use of the following characterization of perfect square Fibonacci and Lucas numbers, which can be found in \cite{Cohn64} (see also \cite{Cohn11}).
\begin{lem}\label{lemLE2}
Let $m\ge 0$. Then:
\begin{itemize}
    \item $F_m$ is a perfect square, i.e., $F_m=t^2$, if and only if \[(m,t)\in \{(0,0),(1,\pm1),(2,\pm1),(12,\pm12)\};\]
    \item $F_m$ equals twice a perfect square, i.e., $F_m=2t^2$, if and only if \[(m,t)\in \{(0,0),(3,\pm1),(6,\pm2)\};\]
    \item $L_m$ is a perfect square, i.e., $L_m=t^2$, if and only if \[(m,t)\in \{(1,\pm1),(3,\pm2)\};\]
    \item $L_m$ equals twice a perfect square, i.e., $L_m=2t^2$, if and only if \[(m,t)\in \{(0,\pm1),(6,\pm3)\}.\]
\end{itemize}
\end{lem}
These preliminary results will be used throughout the subsequent sections to establish the complete solution of equation \eqref{eqn1}.

\section{Proof of Theorem \ref{thm}}\label{S3}

We begin two auxiliary lemmas. For integers $a,b,c\ge0$ we write $3^a11^b17^c=dz^2$, where $d\in\{1,3,11,17,33,51,187,561\}$ is square-free and $z=3^{\lfloor a/2\rfloor}11^{\lfloor b/2\rfloor}17^{\lfloor c/2\rfloor}$. If $(x,y,a,b,c,\lambda)$ is a solution of \eqref{eqn1}, then $\gcd(x,dz)=1$: a prime $q\in\{3,11,17\}$ dividing $x$ and $dz$ would divide $\lambda y^n$, hence $y$.

\begin{lem}\label{lem:2adic}
Let $(x,y,a,b,c,\lambda)$ be a solution of \eqref{eqn1}. Then $y$ is odd, and:
\begin{itemize}
\item[(i)] if $\lambda=2$, then $a\equiv b\pmod 2$ and $d\equiv 1\pmod 8$, that is, $d\in\{1,17,33,561\}$;
\item[(ii)] if $\lambda=4$, then $a\not\equiv b\pmod 2$ and $d\equiv 3\pmod 8$, that is, $d\in\{3,11,51,187\}$.
\end{itemize}
\end{lem}

\begin{proof}
We have already seen that $y$ is odd. If $\lambda\in\{2,4\}$, then $x$ is odd and $x^2+3^a11^b17^c\equiv 1+3^{a+b}\pmod 8$, which is $2$ or $4$ according as $a+b$ is even or odd. Since $2y^n\equiv 2$ or $6$, and $4y^n\equiv 4\pmod 8$, we get $a+b$ even if $\lambda=2$ and $a+b$ odd if $\lambda=4$. Finally $d\equiv 3^{(a+b)\bmod 2}\pmod 8$.
\end{proof}

\begin{lem}\label{lem:parity}
Let $d$ be odd and let $u,v$ be as in Lemma~\ref{lemYU} (with $Z$ odd). In case~(i), $u$ and $v$ are both odd if $\lambda\in\{2,4\}$, and $u\not\equiv v\pmod 2$ if $\lambda=1$. In case~(ii), $u$ and $v$ are both odd.
\end{lem}

\begin{proof}
Everything except the case $\lambda=1$ in case~(i) is part of Lemma~\ref{lemYU}; in that case $u^2+dv^2=Z$ is odd.
\end{proof}

\subsection{The case $n=3$}\label{proofpropm3}

In this case, equation \eqref{eqn1} can be written as
\[
x^2+3^a11^b17^c =\lambda y^{3}.
\]
We reduce the equation to an elliptic curve by introducing suitable variables and parameters. More precisely, we write $a=6a_1+i$, $b=6b_1+j$, $c=6c_1+k$ where $0 \leq i,j,k \leq 5$. Thus, equation \eqref{eqn1} may be rewritten in the form
\[
X^2=Y^3 - \lambda^2 3^i 11^j 17^k,
\]
where
\[
X=\frac{\lambda x}{3^{3a_1} 11^{3b_1} 17^{3c_1}},\qquad Y=\frac{\lambda y}{3^{2a_1} 11^{2b_1} 17^{2c_1}}.
\]
We then determine all $\{3,11,17\}$-integral points on the resulting elliptic curves. Using the command \texttt{SIntegralPoints(E, S)} of \texttt{Magma} \cite{Magma} we compute all possible solutions for $x,y,a,b,c$ satisfying \eqref{eqn1}. The explicit solutions are recorded in Table \ref{tab1} and Table \ref{tab2}.
Table~\ref{tab1} also corrects a misprint in the table for $n=3$ in \cite{Godinho16}: in the notation of \cite{Godinho16}, where the equation is $x^2+2^a3^b17^c=y^n$, the solution listed there as $(x,y,a,b,c)=(548,61,0,3,1)$ should read $(548,67,0,3,1)$.

Moreover, \texttt{Magma} determines all $S$-integral points on the above curves, except for twenty-one quadruples $(i,j,k,\lambda)$, namely:
\begin{itemize}
    \item $(1,3,5,1)$, $(1,5,4,1)$, $(1,5,5,1)$, $(2,3,5,1)$, $(2,5,5,1)$, $(3,5,3,1)$, $(3,5,5,1)$, $(5,4,5,1)$ when $\lambda=1$;
    \item $(1,5,5,2)$, $(2,3,5,2)$, $(2,5,4,2)$, $(2,5,5,2)$, $(5,2,5,2)$, $(5,4,5,2)$ when $\lambda=2$;
    \item $(1,5,1,4)$, $(1,5,5,4)$, $(3,1,5,4)$, $(3,5,5,4)$, $(4,2,4,4)$, $(4,4,2,4)$, $(4,5,5,4)$ when $\lambda=4$.
\end{itemize}
By Lemma~\ref{lem:2adic}, $a$ and $b$, equivalently $i$ and $j$,  have the same parity if $\lambda=2$ and opposite parity if $\lambda=4$. Therefore, eleven of these quadruples can be excluded immediately, and it remains to consider the ten quadruples
\begin{gather*}
(1,3,5,1),\ (1,5,4,1),\ (1,5,5,1),\ (2,3,5,1),\ (2,5,5,1),\\
(3,5,3,1),\ (3,5,5,1),\ (5,4,5,1),\ (1,5,5,2),\ (4,5,5,4).
\end{gather*}
For each of them, the square-free part $d$ of $3^a11^b17^c$ belongs to $\{33,51,187,561\}$, and $h(-33)=4$, $h(-51)=2$, $h(-187)=2$, $h(-561)=16$ are prime to $3$. Since $\gcd(x,dz)=1$ and $y$ is odd, Lemma~\ref{lemYU} applies with $n=3$. In case~(i) we have
\begin{equation}\label{eqp2a}
\frac{x+z\sqrt{-d}}{\sqrt{\lambda}}=\varepsilon_1\left(\frac{u+\varepsilon_2 v\sqrt{-d}}{\sqrt{\lambda}}\right)^3,
\qquad u^2+v^2d=\lambda y,\quad \gcd(u,dv)=1,
\end{equation}
with positive integers $u,v$ and $\varepsilon_1,\varepsilon_2\in\{\pm1\}$. We keep the sign $\varepsilon_1$ outside the cube: absorbing it into the cube would change the sign of $u$ when $\varepsilon_1=-1$. Subtracting the complex conjugate equation gives
\[
\frac{2z\sqrt{-d}}{\sqrt{\lambda}} = \varepsilon_1\left[\left(\frac{u+\varepsilon_2 v\sqrt{-d}}{\sqrt{\lambda}}\right)^3 - \left(\frac{u-\varepsilon_2 v\sqrt{-d}}{\sqrt{\lambda}}\right)^3\right],
\]
and equating the coefficients of $\sqrt{-d}$ we get $\lambda z=\varepsilon_1\varepsilon_2\,v(3u^2-dv^2)$, that is,
\begin{equation}\label{eq:cubic}
\lambda z=\pm v\,(3u^2-d v^2).
\end{equation}
By Lemma~\ref{lem:parity}, if $\lambda\in\{2,4\}$ then $v$ is odd; if $\lambda=1$ then $v\mid z$ by \eqref{eq:cubic}, so $v$ is odd and hence $u$ is even. In all cases $v\mid z$.

Case~(ii) of Lemma~\ref{lemYU} can occur only for $\lambda=1$ and $d\equiv 3\pmod 8$, that is, for $d\in\{51,187\}$; among the ten quadruples this concerns Cases~4, 5 and~8 below. In this case
\[
x+z\sqrt{-d}=\varepsilon_1\left(\frac{U+\varepsilon_2 V\sqrt{-d}}{2}\right)^3,\qquad U^2+dV^2=4y,\quad \gcd(U,dV)=1,
\]
with $\varepsilon_1,\varepsilon_2\in\{\pm1\}$ and odd positive integers $U,V$, and equating the coefficients of $\sqrt{-d}$ we get $8z=\varepsilon_1\varepsilon_2\,V(3U^2-dV^2)$, that is,
\begin{equation}\label{eq:cubic2}
8z=\pm V\,(3U^2-dV^2).
\end{equation}
In particular $V$ is odd and $V\mid z$.

\begin{prop}\label{prop:lambda4}
Every solution of \eqref{eqn1} with $n=3$ and $\lambda=4$ satisfies $d=3$, that is, $a$ is odd and $b$, $c$ are even.
\end{prop}

\begin{proof}
By Lemma~\ref{lem:2adic}, $d\in\{3,11,51,187\}$. Suppose that $d\ne 3$. Then $h(-d)\in\{1,2\}$, and as above we obtain \eqref{eq:cubic} with $\lambda=4$ (case~(ii) of Lemma~\ref{lemYU} does not occur, since $\lambda=4$), that is, $4z=\pm v(3u^2-dv^2)$, where $u$ and $v$ are odd by Lemma~\ref{lem:parity}. Since $u^2\equiv v^2\equiv 1\pmod 8$ and $d\equiv 3\pmod 8$, we have $3u^2-dv^2\equiv 0\pmod 8$, so $8\mid 4z$. This contradicts the fact that $z$ is odd.
\end{proof}
In particular, the quadruple $(4,5,5,4)$, where $d=187$,  gives no solution. This is consistent with Table~\ref{tab2}, where all solutions with $\lambda=4$ have $d=3$.

For the remaining nine quadruples we have $\lambda\in\{1,2\}$. The possible values of $v$ in \eqref{eq:cubic} (with $\kappa=\lambda$) and of $V$ in \eqref{eq:cubic2} (with $\kappa=8$) are described by the following lemma.

\begin{lem}\label{lem:vstruct}
Let $d\in\{33,51,187,561\}$ and $\kappa\in\{1,2,8\}$, and let $u,v$ be positive integers with $v$ odd, $\gcd(u,dv)=1$ and
\[
\kappa z=\pm v(3u^2-dv^2),\qquad z=3^{e_3}11^{e_{11}}17^{e_{17}}.
\]
Then $v=3^{f_3}11^{f_{11}}17^{f_{17}}$, where:
\begin{itemize}
\item[(a)] $f_q=e_q$ for every $q\in\{11,17\}$ with $q\mid d$;
\item[(b)] $f_q\in\{0,e_q\}$ for every $q\in\{11,17\}$ with $q\nmid d$;
\item[(c)] if $3\nmid d$, then either $e_3=f_3=0$, or $e_3\ge2$ and $f_3=e_3-1$;
\item[(d)] if $3\mid d$, then $e_3\ge1$ and $f_3\in\{e_3-1,\,0\}$; moreover, $f_3=0<e_3-1$ is possible only if $d=561$.
\end{itemize}
\end{lem}

\begin{proof}
Since $v$ is odd, $v\mid z$, so $v=3^{f_3}11^{f_{11}}17^{f_{17}}$ with $f_q\le e_q$. Put $W=3u^2-dv^2$; then $|W|=\kappa\, 3^{e_3-f_3}11^{e_{11}-f_{11}}17^{e_{17}-f_{17}}$.

(a) If $q\in\{11,17\}$ divides $d$, then $q\nmid u$ and $W\equiv 3u^2\not\equiv0\pmod q$, so $e_q=f_q$.

(b) If $0<f_q<e_q$, then $q$ divides both $v$ and $W$, hence $q\mid 3u^2$ and $q\mid u$, contradicting $\gcd(u,v)=1$.

(c) Let $3\nmid d$. If $3\nmid v$, then $W\equiv -dv^2\not\equiv 0\pmod 3$, so $e_3=f_3=0$. If $3\mid v$, then $3\nmid u$ and $W\equiv 3u^2\pmod 9$, so $\nu_3(W)=1$ and $e_3=f_3+1\ge2$.

(d) Let $d=3d'$. Then $3\nmid u$ and $W=3(u^2-d'v^2)$, so $e_3\ge 1$. If $3\mid v$, then $3\nmid u^2-d'v^2$ and $f_3=e_3-1$. If $3\nmid v$, then $f_3=0$ and $\nu_3(u^2-d'v^2)=e_3-1$. For $d\in\{33,51\}$ we have $d'\equiv 2\pmod 3$, so $u^2-d'v^2\equiv u^2+v^2\equiv 2\pmod 3$ and $e_3=1$. For $d=561$ we have $d'=187\equiv 1\pmod 3$, and then $e_3\ge 2$.
\end{proof}

In the case analysis below, the exponents $e_q$ are read off from $z$, and we repeatedly use the following facts on quadratic residues: $3$ and $-2$ are squares modulo $11$, while $-1$ and $2$ are not; $-1$ and $2$ are squares modulo $17$, while $3$ is not; the squares modulo $7$ are $0,1,2,4$, and the squares modulo $13$ are $0,1,3,4,9,10,12$. Moreover, $11^6\equiv17^6\equiv3^6\equiv1\pmod 7$, $11^5\equiv 2$, $17^5\equiv 5$, $17^3\equiv 6\pmod 7$, and $3^3\equiv 17^6\equiv 1$, $11^6\equiv -1$, $11^3\equiv5$, $11^5\equiv 7$, $17^5\equiv 10\pmod{13}$.

\smallskip\noindent\textbf{Case 1:}
For $(i,j,k,\lambda)=(1,3,5,1)$, we have $d=561$ and $z=3^{3a_1} 11^{3b_1+1} 17^{3c_1+2}$, so that
\[
3 u^2= 561 v^2 \pm \frac{3^{3a_1} 11^{3b_1+1} 17^{3c_1+2}}{v}.
\]
By Lemma~\ref{lem:vstruct}, $a_1\ge1$ and $v=3^{f}11^{3b_1+1}17^{3c_1+2}$ with $f\in\{3a_1-1,0\}$. If $f=3a_1-1$, we have $u^2 = 3^{6a_1-2} 11^{6b_1+3} 17^{6c_1+5}  \pm 1$. Since $a_1\ge1$, reducing modulo 3 shows that only the positive sign is possible. Modulo $13$ we have $3^{6a_1-2}\equiv 3$ and $11^{6b_1+3}17^{6c_1+5}\equiv(-1)^{b_1}\cdot 5\cdot 10\equiv(-1)^{b_1}\cdot 11$, so $u^2\equiv 1\pm33\equiv 8$ or $7\pmod{13}$, which is impossible.
If $f=0$, then $z/v=3^{3a_1}$ and
\[
u^2=11^{6b_1+3}17^{6c_1+5}\pm 3^{3a_1-1}.
\]
Reduction modulo $11$ forces the positive sign, and reduction modulo $17$ forces $3a_1-1$ to be even, i.e., $a_1$ odd. Then $3^{3a_1-1}\equiv 9\pmod{13}$, and $11^{6b_1+3}17^{6c_1+5}\equiv (-1)^{b_1}\cdot 11\pmod{13}$ as above, so $u^2\equiv 7$ or $11\pmod{13}$, which is impossible.

\smallskip\noindent\textbf{Case 2:}
For $(i,j,k,\lambda)=(1,5,4,1)$, we have $d=33$ and $z=3^{3a_1} 11^{3b_1+2} 17^{3c_1+2}$, which leads to
\[
3 u^2= 33 v^2 \pm \frac{3^{3a_1} 11^{3b_1+2} 17^{3c_1+2}}{v}.
\]
By Lemma~\ref{lem:vstruct}(d), $a_1\ge 1$, and since $d\ne 561$ we must have $f_3=e_3-1=3a_1-1$. Thus $v=3^{3a_1-1}11^{3b_1+2}$ or $v=3^{3a_1-1}11^{3b_1+2}17^{3c_1+2}$. If $v=3^{3a_1-1} 11^{3b_1+2}$, then
\[
u^2=  3^{6a_1-2} 11^{6b_1+5}  \pm 17^{3c_1+2}.
\]
Since $u$ is even, reducing the equation modulo 4 implies that only the positive sign is admissible. This results in either $u^2 \equiv 3 \pmod 7$ or $u^2 \equiv 6 \pmod 7$, both of which are impossible. If $v=3^{3a_1-1} 11^{3b_1+2} 17^{3c_1+2}$, we obtain
\[
u^2=  3^{6a_1-2} 11^{6b_1+5} 17^{6c_1+4}\pm 1.
\]
Reducing the equation modulo 3 shows that only the positive sign is possible, which yields $u^2 \equiv 5 \pmod 7$. This is a contradiction.

\smallskip\noindent\textbf{Case 3:}
For $(i,j,k,\lambda)=(1,5,5,1)$, we have $d=561$ and $z=3^{3a_1} 11^{3b_1+2} 17^{3c_1+2}$, which implies
\[
3 u^2= 561 v^2 \pm \frac{3^{3a_1} 11^{3b_1+2} 17^{3c_1+2}}{v}.
\]
By Lemma~\ref{lem:vstruct}, $a_1\ge1$ and $v=3^{f}11^{3b_1+2}17^{3c_1+2}$ with $f\in\{3a_1-1,0\}$. If $f=3a_1-1$, then
\[
u^2 = 3^{6a_1-2} 11^{6b_1+5} 17^{6c_1+5}  \pm 1,
\]
and reducing modulo $3$ shows that only the positive sign is possible. Since $3^{6a_1-2}\equiv 3^4\equiv 4$, $11^{6b_1+5}\equiv 2$ and $17^{6c_1+5}\equiv 5\pmod 7$, we get $u^2\equiv 40+1\equiv 6\pmod 7$, which is impossible.
If $f=0$, then
\[
u^2=11^{6b_1+5}17^{6c_1+5}\pm 3^{3a_1-1}.
\]
As in Case 1, reduction modulo $11$ and $17$ gives the positive sign and $a_1$ odd. Then $3^{3a_1-1}\equiv 2$ and $11^{6b_1+5}17^{6c_1+5}\equiv 2\cdot 5\equiv 3\pmod 7$, so $u^2\equiv 5\pmod 7$, which is impossible.

\smallskip\noindent\textbf{Case 4:}
For $(i,j,k,\lambda)=(2,3,5,1)$, we have $d=187$ and $z=3^{3a_1+1} 11^{3b_1+1} 17^{3c_1+2}$, and hence
\[
3 u^2= 187 v^2 \pm \frac{3^{3a_1+1} 11^{3b_1+1} 17^{3c_1+2}}{v}.
\]
By Lemma~\ref{lem:vstruct}(c), $e_3=3a_1+1\ne0$, so $a_1\ge1$ and $v=3^{3a_1} 11^{3b_1+1} 17^{3c_1+2}$. Then
\[
u^2 = 3^{6a_1-1} 11^{6b_1+3} 17^{6c_1+5}  \pm 1,
\]
and reducing modulo $3$ shows that only the positive sign is possible. Since $3^{6a_1-1}\equiv 5$, $11^{6b_1+3}\equiv 1$ and $17^{6c_1+5}\equiv 5\pmod 7$, we get $u^2\equiv 25+1\equiv 5\pmod 7$, which is impossible.
In case~(ii) of Lemma~\ref{lemYU}, Lemma~\ref{lem:vstruct} applied to \eqref{eq:cubic2} gives $a_1\ge1$ and $V=3^{3a_1}11^{3b_1+1}17^{3c_1+2}$, so that $3U^2-187V^2=\pm 24$ and
\[
U^2=3^{6a_1-1}11^{6b_1+3}17^{6c_1+5}\pm 8.
\]
Reducing modulo $3$ shows that only the negative sign is possible, and then, as above, $U^2\equiv 4-8\equiv 3\pmod 7$, which is impossible.

\smallskip\noindent\textbf{Case 5:}
For $(i,j,k,\lambda)=(2,5,5,1)$, we have $d=187$ and $z=3^{3a_1+1} 11^{3b_1+2} 17^{3c_1+2}$, yielding
\[
3 u^2= 187 v^2 \pm \frac{3^{3a_1+1} 11^{3b_1+2} 17^{3c_1+2}}{v}.
\]
As in Case 4, Lemma~\ref{lem:vstruct} gives $a_1\ge1$ and $v=3^{3a_1} 11^{3b_1+2} 17^{3c_1+2}$. This leads to
\[
u^2 = 3^{6a_1-1} 11^{6b_1+5} 17^{6c_1+5}  \pm 1,
\]
and reducing modulo $3$ shows that only the positive sign is possible. Modulo $13$ we have $3^{6a_1-1}\equiv 9$ and $11^{6b_1+5}17^{6c_1+5}\equiv(-1)^{b_1}\cdot 7\cdot 10\equiv(-1)^{b_1}\cdot 5$, so $u^2\equiv 1\pm45\equiv 7$ or $8\pmod{13}$, which is impossible.
In case~(ii) of Lemma~\ref{lemYU}, Lemma~\ref{lem:vstruct} applied to \eqref{eq:cubic2} gives $a_1\ge1$ and $V=3^{3a_1}11^{3b_1+2}17^{3c_1+2}$, so that
\[
U^2=3^{6a_1-1}11^{6b_1+5}17^{6c_1+5}\pm 8,
\]
and reducing modulo $3$ shows that only the negative sign is possible. Multiplying by $561^4=3^4\,11^4\,17^4$, we obtain an integral point $(N,M)=(3^{2a_1+1}11^{2b_1+3}17^{2c_1+3},\,561^2U)$ on the elliptic curve
\[
M^2=N^3-8\cdot 561^4=N^3-792394462728.
\]
This curve has rank $0$ (the lower and upper bounds given by \texttt{RankBounds} in \texttt{Magma} coincide) and trivial torsion subgroup; both facts were confirmed with PARI/GP. Hence the curve has no affine rational points, and this branch yields no solution.

\smallskip\noindent\textbf{Case 6:}
For $(i,j,k,\lambda)=(3,5,3,1)$, we have $d=561$ and $z=3^{3a_1+1} 11^{3b_1+2} 17^{3c_1+1}$, which implies
\[
3 u^2= 561 v^2 \pm \frac{3^{3a_1+1} 11^{3b_1+2} 17^{3c_1+1}}{v}.
\]
By Lemma~\ref{lem:vstruct}, $v=3^{f}11^{3b_1+2}17^{3c_1+1}$ with $f\in\{3a_1,0\}$. If $f=3a_1$, then
\[
u^2 = 3^{6a_1} 11^{6b_1+5} 17^{6c_1+3}  \pm 1.
\]
If $a_1>0$, reduction modulo $3$ shows that only the positive sign can occur; if $a_1=0$, the same conclusion follows modulo $4$, because $u$ is even and $11^{6b_1+5}17^{6c_1+3}\equiv 3\pmod 4$. Since $3^{6a_1}\equiv 1$ and $11^{6b_1+5}17^{6c_1+3}\equiv 2\cdot 6\equiv 5\pmod 7$, we get $u^2\equiv 6\pmod 7$, which is impossible.
If $f=0<3a_1$, then $z/v=3^{3a_1+1}$ and
\[
u^2=11^{6b_1+5}17^{6c_1+3}\pm 3^{3a_1}.
\]
Reduction modulo $11$ gives the positive sign, and reduction modulo $17$ gives $a_1$ even. Then $3^{3a_1}\equiv1$ and, as above, $11^{6b_1+5}17^{6c_1+3}\equiv 5\pmod 7$, so $u^2\equiv 6\pmod 7$, which is impossible.

\smallskip\noindent\textbf{Case 7:}
For $(i,j,k,\lambda)=(3,5,5,1)$, we have $d=561$ and $z=3^{3a_1+1} 11^{3b_1+2} 17^{3c_1+2}$, which yields
\[
3 u^2= 561 v^2 \pm \frac{3^{3a_1+1} 11^{3b_1+2} 17^{3c_1+2}}{v}.
\]
By Lemma~\ref{lem:vstruct}, $v=3^{f}11^{3b_1+2}17^{3c_1+2}$ with $f\in\{3a_1,0\}$. If $f=3a_1$, then
\[
u^2 = 3^{6a_1} 11^{6b_1+5} 17^{6c_1+5}  \pm 1,
\]
and only the positive sign is possible (modulo $3$ if $a_1>0$, and modulo $4$ if $a_1=0$, as in Case 6). Put $B=6b_1+5$ and $C=6c_1+5$. Since $u$ is even, $u-1$ and $u+1$ are coprime odd positive integers with $(u-1)(u+1)=3^{6a_1}11^B17^C$. Hence each of the prime powers $11^B$, $17^C$ and, if $a_1\ge1$, $3^{6a_1}$ divides exactly one of $P=u-1$ and $Q=u+1$; moreover $P>1$, as $3^{6a_1}11^B17^C>3$. Since $B$ and $C$ are odd, $11^B\equiv 17^C\equiv 2\pmod 3$. If $a_1=0$, then $\{P,Q\}=\{11^B,17^C\}$ and $Q-P\equiv 0\pmod 3$, which is impossible. If $a_1\ge1$, then $Q\equiv 2\pmod 3$ when $3\mid P$, and $P\equiv 1\pmod 3$ when $3\mid Q$; hence $2=Q-P$ is one of
\[
17^C-3^{6a_1}11^B,\qquad 11^B-3^{6a_1}17^C,\qquad 3^{6a_1}-11^B17^C.
\]
Modulo $7$ we have $3^{6a_1}\equiv 1$, $11^B\equiv 2$ and $17^C\equiv 5$, so these numbers are congruent to $3$, $4$ and $5\pmod 7$, respectively. Hence this branch gives no solution.
If $f=0<3a_1$, then
\[
u^2=11^{6b_1+5}17^{6c_1+5}\pm 3^{3a_1}.
\]
Reduction modulo $11$ gives the positive sign, and reduction modulo $17$ shows that $a_1=2t$ is even, with $t\ge1$. Then
\[
(u-3^{3t})(u+3^{3t})=11^{B}17^{C}.
\]
Since $u$ is even, both factors are odd. Their greatest common divisor divides $2\cdot 3^{3t}$ and $11^B17^C$, hence they are coprime. As both factors are positive, we get
\[
2\cdot 3^{3t}=(u+3^{3t})-(u-3^{3t})\in\{\,11^B17^C-1,\ 17^C-11^B,\ 11^B-17^C\,\}.
\]
Modulo $13$ we have $2\cdot 3^{3t}\equiv 2$, whereas $11^B17^C-1\equiv(-1)^{b_1}\cdot 70-1\equiv 4$ or $7$. Modulo $7$ we have $2\cdot 3^{3t}\equiv \pm2$, whereas $17^C-11^B\equiv 5-2=3$, so that $\pm(17^C-11^B)\equiv 3$ or $4$. Hence this case is impossible.

\smallskip\noindent\textbf{Case 8:}
For $(i,j,k,\lambda)=(5,4,5,1)$, we have $d=51$ and $z=3^{3a_1+2} 11^{3b_1+2} 17^{3c_1+2}$, which yields
\[
3 u^2= 51 v^2 \pm \frac{3^{3a_1+2} 11^{3b_1+2} 17^{3c_1+2}}{v}.
\]
By Lemma~\ref{lem:vstruct}(d), since $d\ne561$, we have $f_3=e_3-1=3a_1+1$, so $v=3^{3a_1+1}17^{3c_1+2}$ or $v=3^{3a_1+1}11^{3b_1+2}17^{3c_1+2}$. If $v=3^{3a_1+1} 17^{3c_1+2}$, then
\[
u^2=  3^{6a_1+2} 17^{6c_1+5}  \pm 11^{3b_1+2}.
\]
Reducing modulo $3$, we see that either the sign on the right-hand side is positive and $3b_1+2$ is even, or the sign is negative and $3b_1+2$ is odd. Both cases are easily eliminated modulo $4$, since $u$ is even. Now assume that $v=3^{3a_1+1} 11^{3b_1+2} 17^{3c_1+2}$. Then
\[
u^2=  3^{6a_1+2} 11^{6b_1+4} 17^{6c_1+5}\pm 1.
\]
Reducing modulo $3$, it follows that only the positive sign is possible. Since $3^{6a_1+2}\equiv 2$, $11^{6b_1+4}\equiv 4$ and $17^{6c_1+5}\equiv 5\pmod 7$, we get $u^2\equiv 40+1\equiv 6\pmod 7$, which is impossible.
In case~(ii) of Lemma~\ref{lemYU}, Lemma~\ref{lem:vstruct} applied to \eqref{eq:cubic2} gives $V=3^{3a_1+1}17^{3c_1+2}$ or $V=3^{3a_1+1}11^{3b_1+2}17^{3c_1+2}$. In the first case
\[
U^2=3^{6a_1+2}17^{6c_1+5}\pm 8\cdot 11^{3b_1+2}.
\]
Reducing modulo $3$, either the sign is positive and $b_1$ is odd, or the sign is negative and $b_1$ is even. In the former case $U^2\equiv 3+2\equiv 5\pmod 7$. In the latter case, using $3^{6a_1+2}17^{6c_1+5}\equiv -1$ and $8\cdot 11^{3b_1+2}\equiv 6\cdot 5^{b_1}\equiv \pm6\pmod{13}$, we get $U^2\equiv 5$ or $6\pmod{13}$. Both are impossible. In the second case
\[
U^2=3^{6a_1+2}11^{6b_1+4}17^{6c_1+5}\pm 8,
\]
and reducing modulo $3$ shows that only the negative sign is possible; then $U^2\equiv (-1)^{b_1}\cdot 10-8\equiv 2$ or $8\pmod{13}$, which is impossible.

\smallskip\noindent\textbf{Case 9:}
For $(i,j,k,\lambda)=(1,5,5,2)$, we have $d=561$ and $z=3^{3a_1} 11^{3b_1+2} 17^{3c_1+2}$, which yields
\[
3 u^2= 561 v^2 \pm 2\cdot \frac{3^{3a_1} 11^{3b_1+2} 17^{3c_1+2}}{v}.
\]
Here $u$ and $v$ are odd by Lemma~\ref{lem:parity}. By Lemma~\ref{lem:vstruct}, $a_1\ge1$ and $v=3^{f}11^{3b_1+2}17^{3c_1+2}$ with $f\in\{3a_1-1,0\}$. If $f=3a_1-1$, we obtain
\[
u^2=  3^{6a_1-2} 11^{6b_1+5} 17^{6c_1+5} \pm 2.
\]
Reducing modulo $3$ shows that only the negative sign is possible. Consequently, $u^2 \equiv 3 \pmod 7$, a contradiction.
If $f=0$, then
\[
u^2=11^{6b_1+5}17^{6c_1+5}\pm 2\cdot 3^{3a_1-1}.
\]
Reduction modulo $11$ gives the negative sign, and reduction modulo $17$ then shows that $3a_1-1$ is even, i.e., $a_1$ is odd. Hence $2\cdot 3^{3a_1-1}\equiv 4$ and $u^2\equiv 3-4\equiv 6\pmod 7$, which is impossible.

\smallskip\noindent\textbf{Case 10:}
For $(i,j,k,\lambda)=(4,5,5,4)$ we have $d=187\ne 3$, so this case is excluded by Proposition~\ref{prop:lambda4}.

This completes the proof of Theorem~\ref{thm} for $n=3$.

\subsection{The case $n=4$}\label{proofpropm4}

Suppose that $n=4$. In this situation, we may write \eqref{eqn1} as
\begin{equation}\label{eqm41}
x^2+3^a 11^b 17^c=\lambda y^4.
\end{equation}
We write $a=4a_1+i$, $b=4b_1+j$ and $c=4c_1+k$ where $0 \leq i,j,k\leq 3 $. Thus, the equation \eqref{eqm41} is of the form
\[
X^2 =\lambda Y^4 - 3^i11^j17^k,
\]
where
\[
X= \frac{x}{3^{2a_1} 11^{2b_1} 17^{2c_1}},\qquad Y= \frac{y}{ 3^{a_1} 11^{b_1} 17^{c_1}}.
\]
We employ the command \texttt{SIntegralLjunggrenPoints} of \texttt{Magma} to determine all $\{3,11,17\}$-integral points on these $192$ quartic curves. The complete list of solutions in this case is presented in Table \ref{tab3}.

\subsection{The case $n\geq 5$}\label{proofpropp}

Let $n\geq 5$. If $n$ has no prime factor $p\ge5$, then $n=2^s3^t$. If $t\ge1$, then $n=3k$ with $k\ge2$ and $y^n=(y^k)^3$, so $y^k$ is the $y$-value of a solution of \eqref{eqn1} with $n=3$; if $t=0$, then $s\ge3$ and $y^n=(y^{2^{s-2}})^4$, so $y^{2^{s-2}}$ is the $y$-value of a solution with $n=4$. By Tables~\ref{tab1}, \ref{tab2} and \ref{tab3}, no $y$-value greater than $1$ in these tables is a perfect power, so these cases give no solutions with $y>1$. Hence we may assume that $n$ has a prime factor $p\ge5$; replacing $y$ by $y^{n/p}$, it suffices to solve
\begin{equation}\label{eqp1}
x^2+3^a11^b17^c =\lambda y^p,\qquad x\geq 1,\ y>1,\ \gcd(x,y)=1,\ a,b,c\geq 0,\ p\geq 5 \text{ prime},
\end{equation}
where $\lambda\in\{1,2,4\}$. At the end of this subsection we show that the only solutions of \eqref{eqp1} have $p=5$ and $y\in\{3,5\}$. Since $3$ and $5$ are not perfect powers, $n=p$ in that case, and Theorem~\ref{thm} follows.

Write $3^a11^b 17^c=dz^2$ as before, so that $d=3^{i}11^{j} 17^{k}$ and $z=3^{a_1}11^{b_1} 17^{c_1}$ with $a=2a_1+i$, $b=2b_1+j$, $c=2c_1+k$ and $i,j,k\in\{0,1\}$. The class numbers are $h(-1)=h(-3)=h(-11)=1$, $h(-51)=h(-187)=2$, $h(-17)=h(-33)=4$ and $h(-561)=16$, hence $\gcd(h(-d), p)=1$. Thus, by Lemma \ref{lemYU} (case~(ii) does not occur, since $3\nmid p$), we have
\begin{equation}\label{eqp2}
\frac{x+z\sqrt{-d}}{\sqrt{\lambda}}=\varepsilon_1\left(\frac{u+\varepsilon_2 v\sqrt{-d}}{\sqrt{\lambda}}\right)^p,
\end{equation}
where $u$ and $v$ are positive integers satisfying $u^2+v^2d=\lambda y$ and $\gcd(u,dv)=1$. Here $\varepsilon_1,\varepsilon_2\in\{\pm1\}$. We first assume $d\neq3$; the case $d=3$ is treated separately at the end. Put
\[
\alpha:=\frac{u+\varepsilon_2 v\sqrt{-d}}{\sqrt{\lambda}},\qquad \beta:=\frac{u-\varepsilon_2 v\sqrt{-d}}{\sqrt{\lambda}},
\]
so that \eqref{eqp2} reads $(x+z\sqrt{-d})/\sqrt{\lambda}=\varepsilon_1\alpha^p$ and, by complex conjugation, $(x-z\sqrt{-d})/\sqrt{\lambda}=\varepsilon_1\beta^p$. We keep $\varepsilon_1$ outside the $p$-th power, so that $u$ and $v$ remain positive.
By Lemmas~\ref{lem:2adic} and \ref{lem:parity}, $\alpha^2=(u^2-dv^2+2\varepsilon_2uv\sqrt{-d})/\lambda$ is an algebraic integer, hence so are $\alpha$ and $\beta$. We claim that $(\alpha,\beta)$ is a Lehmer pair. Indeed,
\[
(\alpha+\beta)^2=\frac{4u^2}{\lambda},\qquad \alpha\beta=\frac{u^2+dv^2}{\lambda}=y.
\]
Both quantities are non-zero rational integers. Moreover, since $y$ is odd and $\gcd(u,dv)=1$, they are coprime. Finally, $\alpha/\beta$ is not a root of unity. If it were, then
\[
\frac{u+\varepsilon_2v\sqrt{-d}}{u-\varepsilon_2v\sqrt{-d}}
\]
would be a root of unity in $\mathbb Q(\sqrt{-d})$. The possibilities $\pm1$ force $uv=0$. The only other possibilities occur for $d=1$, namely $\pm i$, and they force $u=v$. Then $u=v=1$, since $\gcd(u,v)=1$, so $\lambda y=2$ and $y=1$, which is excluded. Hence $(\alpha,\beta)$ is a Lehmer pair and $(A,B)=((\alpha+ \beta)^2,(\alpha- \beta)^2)=(4u^2/\lambda,-4v^2d/\lambda)$ is the corresponding Lehmer parameter. From \eqref{eqp2}, we get $\Leh_p(\alpha,\beta)=(\alpha^p-\beta^p)/(\alpha-\beta)=\varepsilon_1\varepsilon_2\,z/v$, so that
\begin{equation} \label{eqp4}
|\Leh_p(\alpha, \beta)|=\frac{z}{v}=\frac{3^{a_1}11^{b_1} 17^{c_1}}{v}.
\end{equation}

Suppose that $q$ is a primitive divisor of $\Leh_p(\alpha, \beta)$. By \eqref{eqp4}, $\Leh_p(\alpha,\beta)$ is odd, so $q\in\{3,11,17\}$, and by Lemma~\ref{lemLE} we have $q\equiv\pm1\pmod p$. Since $p\geq 5$, this excludes $q=3$ and $q=17$, and forces $q=11$ and $p=5$.

Let $q=11$. Then, from the properties of a primitive divisor, $q \nmid \Delta=(\alpha^2-\beta^2)^2=-16u^2v^2d/\lambda^2$, and therefore $d\in\{1,17, 51\}$ (recall $d\ne3$). Note that $\left(\frac{\Delta}{11}\right)=\left(\frac{-d}{11}\right)$, which equals $1$ for $d=17,51$ and $-1$ for $d=1$. Thus, since Lemma~\ref{lemLE} gives $\left(\frac{\Delta}{11}\right)\equiv 11\equiv 1\pmod 5$, the only possible values of $d$ are $17$ and $51$. Now we need to examine these cases.

\smallskip\noindent\textbf{$q=11$ is a primitive divisor with $p=5$ and $d\in\{17,51\}$.}
Equating the imaginary parts in \eqref{eqp2}, we get
\begin{equation} \label{eqp6}
\lambda^2 3^{a_1}11^{b_1}17^{c_1}=\varepsilon v\,E(u,v),\qquad E(u,v)=5u^4-10u^2v^2d+v^4d^2,
\end{equation}
where $\varepsilon=\varepsilon_1\varepsilon_2\in\{\pm 1\}$.
We claim that $v=3^{a_1}17^{c_1}$. First, $v$ is odd: for $\lambda=1$ because $v\mid z$, and for $\lambda\in\{2,4\}$ by Lemma~\ref{lem:parity}. Hence $v\mid z$. Since $11\nmid\Delta$, we have $11\nmid v$. Since $17\mid d$ and $17\nmid u$, we have $E(u,v)\equiv 5u^4\not\equiv0\pmod{17}$. Modulo $3$, if $d=51$ then $E(u,v)\equiv 5u^4\not\equiv0$ because $3\nmid u$. If $d=17$, then $E(u,v)\equiv 2u^4+u^2v^2+v^4\pmod 3$, which is non-zero since $u$ and $v$ are not both divisible by $3$. Therefore $3\nmid E(u,v)$ and $17\nmid E(u,v)$, which proves the claim, and \eqref{eqp6} becomes
\[
\lambda^2 11^{b_1}=\varepsilon\,(5u^4-10u^2v^2d+v^4d^2),\qquad v=3^{a_1}17^{c_1}.
\]
Write $b_1=2b_3+b_2$ with $b_2\in\{0,1\}$ and put $\eta:=\varepsilon 11^{b_2}\in\{\pm1,\pm11\}$. Dividing by $v^4$, we see that
\[
(X,Y):=\left(\frac{u}{v},\ \frac{\lambda 11^{b_3}}{v^2}\right)
\]
is a $\{3,17\}$-integral point on one of the eight quartic curves
\[
\eta Y^2=5X^4-10dX^2+d^2,\qquad \eta\in\{\pm1,\pm 11\},\ d\in\{17,51\}.
\]
Using the subroutine \texttt{SIntegralLjunggrenPoints} of \texttt{Magma}, we compute all $\{3,11,17\}$-integral points on these curves, and none of them leads to a solution of \eqref{eqn1}.

Now assume that $\Leh_p(\alpha,\beta)$ has no primitive divisors. By Lemma~\ref{lemBH}, $p\in\{5,7,13\}$. We treat all three cases with the parameters $(A,B)=\left( \frac{4u^2}{\lambda}, -\frac{4v^2d}{\lambda} \right)$ of the Lehmer sequences. Since $A>0$, while the parameters listed in Lemma~\ref{lemBH} have positive first coordinate, the pair equivalent to $(A,B)$ in Lemma~\ref{lemBH} has parameters exactly $(A,B)$. Recall also that $u$ is odd if $\lambda\in\{2,4\}$ (Lemma~\ref{lem:parity}) and that $y$ is odd.

\smallskip\noindent\textbf{The case $p=5$.}
By Lemma~\ref{lemBH}, either $(A,B)=(F_{m+2\sigma},F_{m+2\sigma}-4F_m)$ with $m\ge3$, or $(A,B)=(L_{m+2\sigma},L_{m+2\sigma}-4L_m)$ with $m\ge0$, $m\ne1$, where $\sigma\in\{\pm1\}$; the additional class $(A,B)=(1,5)$ is excluded, since $B=-4v^2d/\lambda<0$. In both cases
\[
A-B=\frac{4(u^2+dv^2)}{\lambda}=4y,
\]
so that $y=F_m$ in the Fibonacci case and $y=L_m$ in the Lucas case. Moreover, $4u^2/\lambda=F_{m+2\sigma}$ (resp. $L_{m+2\sigma}$) is a perfect square for $\lambda\in\{1,4\}$ and twice a perfect square for $\lambda=2$, and $dv^2=\lambda y-u^2$.

\emph{Fibonacci case.} By Lemma~\ref{lemLE2}: for $\lambda=1$, $F_{m+2\sigma}=(2u)^2$ gives $m+2\sigma=12$ and $u=6$; for $\lambda=2$, $F_{m+2\sigma}=2u^2$ with $u$ odd gives $m+2\sigma=3$ and $u=1$; for $\lambda=4$, $F_{m+2\sigma}=u^2$ with $u$ odd gives $m+2\sigma\in\{1,2\}$ and $u=1$. Together with $m\ge3$, this leaves the following possibilities:
\begin{center}
\begin{tabular}{@{}cccccl@{}}
\toprule
$\lambda$ & $m+2\sigma$ & $u$ & $m$ & $y=F_m$ & $dv^2=\lambda y-u^2$\\
\midrule
$1$ & $12$ & $6$ & $10$ & $55$ & $19$ \\
$1$ & $12$ & $6$ & $14$ & $377$ & $341=11\cdot31$ \\
$2$ & $3$ & $1$ & $5$ & $5$ & $9$, so $(d,v)=(1,3)$ \\
$4$ & $1$ & $1$ & $3$ & $2$ & ($y$ even) \\
$4$ & $2$ & $1$ & $4$ & $3$ & $11$, so $(d,v)=(11,1)$ \\
\bottomrule
\end{tabular}
\end{center}
Since $d\in\{1,3,11,17,33,51,187,561\}$, only two rows survive. For $(\lambda,u,v,d)=(2,1,3,1)$, \eqref{eqp2} gives $x+z\sqrt{-1}=\pm(1\pm 3\sqrt{-1})^5/4=\pm(79\mp 3\sqrt{-1})$. Hence $x=79$, $z=3$ and $3^a11^b17^c=9$, which is the solution
\[
(x,y,a,b,c,\lambda)=(79,5,2,0,0,2),\qquad 79^2+3^2=2\cdot 5^5.
\]
For $(\lambda,u,v,d)=(4,1,1,11)$, we get $x+z\sqrt{-11}=\pm(1\pm\sqrt{-11})^5/16=\pm(31\pm\sqrt{-11})$. Hence $x=31$ and $z=1$, which is the solution
\[
(x,y,a,b,c,\lambda)=(31,3,0,1,0,4),\qquad 31^2+11=4\cdot 3^5.
\]

\emph{Lucas case.} The index $m+2\sigma=-2$ (for $m=0$) gives $L_{-2}=3$, which is neither a square nor twice a square, so Lemma~\ref{lemLE2} applies. For $\lambda=1$, $L_{m+2\sigma}=(2u)^2$ gives $m+2\sigma=3$, $u=1$, so $m=5$, $y=L_5=11$ and $dv^2=10$, which is impossible. For $\lambda=2$, $L_{m+2\sigma}=2u^2$ gives $(m+2\sigma,u)\in\{(0,1),(6,3)\}$. The first gives $m=2$, $y=3$, $dv^2=5$; the second gives $m\in\{4,8\}$, $y\in\{7,47\}$ and $dv^2\in\{5,85\}$, all impossible. For $\lambda=4$, $L_{m+2\sigma}=u^2$ with $u$ odd gives $m+2\sigma=1$, $u=1$, so $m=3$ and $y=L_3=4$ is even, which is impossible.

Therefore, the case $p=5$ with $\Leh_5(\alpha,\beta)$ without a primitive divisor gives precisely the two solutions $(79,5,2,0,0,2)$ and $(31,3,0,1,0,4)$.

\smallskip\noindent\textbf{The cases $p=7$ and $p=13$.}
For $p=7$, we have $A=4u^2/\lambda\in\{1,3,5,13,14\}$ by Lemma~\ref{lemBH}(ii). This forces $\lambda=4$, $u=1$ and $A=1$, hence $B=-dv^2\in\{-7,-19\}$ and $d\in\{7,19\}$, which is impossible. For $p=13$, $(A,B)=(1,-7)$ similarly forces $\lambda=4$, $u=1$ and $dv^2=7$, which is impossible.

\smallskip\noindent\textbf{The exceptional case $d=3$.}
It remains to consider the case $d=3$. By Lemma~\ref{lem:2adic}, $\lambda\in\{1,4\}$, so $\gamma:=(x+z\sqrt{-3})/\sqrt{\lambda}$ lies in the ring of integers $\mathcal{O}_K$ of $K=\mathbb{Q}(\sqrt{-3})$. The elements $\gamma$ and $\overline{\gamma}$ are coprime in $\mathcal O_K$: a common prime ideal divisor would divide $\gamma\overline{\gamma}=y^p$ and $\gamma+\overline{\gamma}=2x/\sqrt{\lambda}$, which is impossible since $y$ is odd and $\gcd(x,y)=1$. As $\mathcal{O}_K$ is a principal ideal domain whose unit group has order $6$, which is prime to $p$, there exists $\theta\in\mathcal O_K$ with $\theta^p=\gamma$. We write
\[
\theta=\frac{U+V\sqrt{-3}}{2\sqrt{\lambda}},\qquad U,V\in\mathbb{Z},
\]
and take $\alpha=\theta$, $\beta=\overline{\theta}$. Then
\[
\alpha^p-\beta^p=\frac{2z\sqrt{-3}}{\sqrt{\lambda}},\qquad
\alpha\beta=y,\qquad
(\alpha+\beta)^2=\frac{U^2}{\lambda},\qquad
(\alpha-\beta)^2=-\frac{3V^2}{\lambda}.
\]
Here $(\alpha+\beta)^2$ and $\alpha\beta$ are non-zero integers. They are coprime, because a prime ideal dividing both would divide $\alpha$ and $\beta$, hence $\gamma+\overline\gamma=\alpha^p+\beta^p$ and $y$, which is impossible as above. Moreover, $\alpha/\beta$ is not a root of unity. Otherwise $\gamma/\overline{\gamma}=\zeta$ for a sixth root of unity $\zeta$. The cases $\zeta=\pm1$ give $xz=0$. If $\zeta=(s+t\sqrt{-3})/2$ with $s,t\in\{\pm1\}$, then comparing coefficients in $2(x+z\sqrt{-3})=(s+t\sqrt{-3})(x-z\sqrt{-3})$ gives $x=3z$ (if $s=1$) or $x=z$ (if $s=-1$). The former contradicts $\gcd(x,3z)=1$. The latter gives $x=z=1$, so $\lambda y^p=4$ and $y=1$, which is excluded. Therefore $(\alpha,\beta)$ is a Lehmer pair with parameters
\[
(A,B)=\left(\frac{U^2}{\lambda},-\frac{3V^2}{\lambda}\right),
\qquad\text{and}\qquad
\Leh_p(\alpha,\beta)=\frac{\alpha^p-\beta^p}{\alpha-\beta}=\frac{2z}{V}.
\]
By Remark~\ref{rem:two}, $2$ is not a primitive divisor of $\Leh_p(\alpha,\beta)$, so any primitive divisor $q$ belongs to $\{3,11,17\}$. If $\Leh_p(\alpha,\beta)$ has a primitive divisor $q$, then by Lemma~\ref{lemLE} we have $q\equiv \pm1 \pmod p$. This excludes $q=3$ and $q=17$, so $q=11$ and $p=5$. Since $11\nmid\Delta=-3U^2V^2/\lambda^2$, Lemma~\ref{lemLE} gives
\[
11\equiv \left(\frac{\Delta}{11}\right)=\left(\frac{-3}{11}\right)=-1\pmod 5,
\]
which is false. Therefore $\Leh_p(\alpha,\beta)$ has no primitive divisor, and $p\in\{5,7,13\}$ by Lemma~\ref{lemBH}.

As before, $A=U^2/\lambda>0$, so the parameters of $(\alpha,\beta)$ appear in Lemma~\ref{lemBH} exactly as $(A,B)$; in particular, the class $(A,B)=(1,5)$ is excluded, since $B<0$. For $p=7$, note that $-B=3V^2/\lambda$ is three times a square (if $\lambda=4$, then $V$ is even). Since $-B\in\{7,19,5,3,22\}$, this forces $B=-3$ and hence $(A,B)=(13,-3)$; but $U^2/\lambda=13$ is impossible for $\lambda\in\{1,4\}$. For $p=13$, $-B=7$ is not three times a square. For $p=5$, we again have $A-B=(U^2+3V^2)/\lambda=4y$, so $y=F_m$ (resp. $y=L_m$). Further, $A=U^2/\lambda$ and $-B/3=V^2/\lambda$ are perfect squares; for $\lambda=4$ note that $U$ and $V$ are even. In the Fibonacci case, $F_{m+2\sigma}$ is a non-zero square, so $m+2\sigma\in\{1,2,12\}$. With $m\ge3$ this gives $(m,y)\in\{(3,2),(4,3),(10,55),(14,377)\}$, and then $-B=4F_m-F_{m+2\sigma}\in\{7,11,76,1364\}$. Here $y=2$ is even, and $11$, $76$, $1364$ are not three times a square. In the Lucas case, $L_{m+2\sigma}$ is a square, so $m+2\sigma\in\{1,3\}$ and $(m,y)\in\{(3,4),(5,11)\}$. Here $y=4$ is even, and for $m=5$ we get $-B=44-4=40$, which is not three times a square. Hence the case $d=3$ gives no solution.

Consequently, every solution of \eqref{eqp1} has $p=5$ and $y\in\{3,5\}$. This completes the proof of Theorem~\ref{thm}.

\begin{table}[p]
\centering
\caption[Solutions for $n=3$, $\lambda=1$]{All solutions of \eqref{eqn1} for $n = 3$ and $\lambda=1$. Here $(X,Y)$ is the corresponding point on $X^2=Y^3-3^i11^j17^k$ and $d$ is the square-free part of $3^a11^b17^c$.}\label{tab1}
\small
\begin{tabular}{@{}lllrrrrrr@{}}
\toprule
$X$ & $Y$ & $(i,j,k)$ & $a$ & $b$ & $c$ & $d$ & $x$ & $y$ \\
\midrule
$4$ & $3$ & $(0,1,0)$ & 0 & 1 & 0 & 11 & 4 & 3 \\
$58$ & $15$ & $(0,1,0)$ & 0 & 1 & 0 & 11 & 58 & 15 \\
$5066/27$ & $295/9$ & $(0,1,0)$ & 6 & 1 & 0 & 11 & 5066 & 295 \\
$918584/132651$ & $10123/2601$ & $(0,1,0)$ & 6 & 1 & 6 & 11 & 918584 & 10123 \\
$799027820/3581577$ & $861139/23409$ & $(0,1,0)$ & 12 & 1 & 6 & 11 & 799027820 & 861139 \\
$358550/27$ & $5047/9$ & $(0,1,1)$ & 6 & 1 & 1 & 187 & 358550 & 5047 \\
$14$ & $15$ & $(0,1,2)$ & 0 & 1 & 2 & 11 & 14 & 15 \\
$670$ & $111$ & $(0,1,4)$ & 0 & 1 & 4 & 11 & 670 & 111 \\
$2$ & $5$ & $(0,2,0)$ & 0 & 2 & 0 & 1 & 2 & 5 \\
$908/27$ & $97/9$ & $(0,2,0)$ & 6 & 2 & 0 & 1 & 908 & 97 \\
$7670$ & $389$ & $(0,2,2)$ & 0 & 2 & 2 & 1 & 7670 & 389 \\
$9324$ & $443$ & $(0,3,0)$ & 0 & 3 & 0 & 11 & 9324 & 443 \\
$50986/27$ & $1375/9$ & $(1,0,1)$ & 7 & 0 & 1 & 51 & 50986 & 1375 \\
$5320/27$ & $307/9$ & $(1,0,2)$ & 7 & 0 & 2 & 3 & 5320 & 307 \\
$20818/27$ & $757/9$ & $(1,1,1)$ & 7 & 1 & 1 & 561 & 20818 & 757 \\
$910/27$ & $103/9$ & $(1,2,0)$ & 7 & 2 & 0 & 3 & 910 & 103 \\
$14259970/729$ & $58807/81$ & $(1,4,0)$ & 13 & 4 & 0 & 3 & 14259970 & 58807 \\
$140768/27$ & $2707/9$ & $(2,1,2)$ & 8 & 1 & 2 & 11 & 140768 & 2707 \\
$56278/27$ & $2095/9$ & $(2,1,4)$ & 8 & 1 & 4 & 11 & 56278 & 2095 \\
$1549034/35937$ & $15613/1089$ & $(2,2,0)$ & 8 & 8 & 0 & 1 & 1549034 & 15613 \\
$80$ & $19$ & $(3,0,1)$ & 3 & 0 & 1 & 51 & 80 & 19 \\
$548$ & $67$ & $(3,0,1)$ & 3 & 0 & 1 & 51 & 548 & 67 \\
$46$ & $13$ & $(4,0,0)$ & 4 & 0 & 0 & 1 & 46 & 13 \\
$170$ & $31$ & $(4,1,0)$ & 4 & 1 & 0 & 11 & 170 & 31 \\
$208$ & $67$ & $(4,1,2)$ & 4 & 1 & 2 & 11 & 208 & 67 \\
$1124$ & $115$ & $(4,1,2)$ & 4 & 1 & 2 & 11 & 1124 & 115 \\
$175562$ & $3415$ & $(4,3,4)$ & 4 & 3 & 4 & 11 & 175562 & 3415 \\
$10$ & $7$ & $(5,0,0)$ & 5 & 0 & 0 & 3 & 10 & 7 \\
$7910$ & $397$ & $(5,1,0)$ & 5 & 1 & 0 & 33 & 7910 & 397 \\
$1610$ & $223$ & $(5,2,2)$ & 5 & 2 & 2 & 3 & 1610 & 223 \\
$37520$ & $1123$ & $(5,2,2)$ & 5 & 2 & 2 & 3 & 37520 & 1123 \\
\bottomrule
\end{tabular}
\end{table}

\begin{table}[p]
\centering
\caption[Solutions for $n=3$, $\lambda=2,4$]{All solutions of \eqref{eqn1} for $n = 3$ and $\lambda=2,4$. Here $(X,Y)$ is the corresponding point on $X^2=Y^3-\lambda^2 3^i11^j17^k$.}\label{tab2}
\small
\begin{tabular}{@{}lllrrrrrrr@{}}
\toprule
$X$ & $Y$ & $(i,j,k)$ & $a$ & $b$ & $c$ & $d$ & $x$ & $y$ & $\lambda$ \\
\midrule
$2$ & $2$ & $(0,0,0)$ & 0 & 0 & 0 & 1 & 1 & 1 & 2 \\
$1090/27$ & $106/9$ & $(0,0,0)$ & 6 & 0 & 0 & 1 & 545 & 53 & 2 \\
$1358/27$ & $130/9$ & $(0,2,0)$ & 6 & 2 & 0 & 1 & 679 & 65 & 2 \\
$702$ & $82$ & $(0,4,0)$ & 0 & 4 & 0 & 1 & 351 & 41 & 2 \\
$19682/27$ & $730/9$ & $(1,1,1)$ & 7 & 1 & 1 & 561 & 9841 & 365 & 2 \\
$148881770/27$ & $280906/9$ & $(2,0,2)$ & 8 & 0 & 2 & 1 & 74440885 & 140453 & 2 \\
$2827158670/27$ & $1999402/9$ & $(2,2,1)$ & 8 & 2 & 1 & 17 & 1413579335 & 999701 & 2 \\
$2186/27$ & $730/9$ & $(2,4,0)$ & 8 & 4 & 0 & 1 & 1093 & 365 & 2 \\
$26$ & $10$ & $(4,0,0)$ & 4 & 0 & 0 & 1 & 13 & 5 & 2 \\
$2870$ & $202$ & $(4,0,1)$ & 4 & 0 & 1 & 17 & 1435 & 101 & 2 \\
$10$ & $34$ & $(4,2,0)$ & 4 & 2 & 0 & 1 & 5 & 17 & 2 \\
$55214$ & $1450$ & $(4,2,0)$ & 4 & 2 & 0 & 1 & 27607 & 725 & 2 \\
$821278/27$ & $8770/9$ & $(4,2,0)$ & 10 & 2 & 0 & 1 & 410639 & 4385 & 2 \\
$179450$ & $3226$ & $(4,4,2)$ & 4 & 4 & 2 & 1 & 89725 & 1613 & 2 \\
$552106$ & $6730$ & $(5,1,1)$ & 5 & 1 & 1 & 561 & 276053 & 3365 & 2 \\
$8290/27$ & $586/9$ & $(5,1,1)$ & 11 & 1 & 1 & 561 & 4145 & 293 & 2 \\
\midrule
$4$ & $4$ & $(1,0,0)$ & 1 & 0 & 0 & 3 & 1 & 1 & 4 \\
$148$ & $28$ & $(1,0,0)$ & 1 & 0 & 0 & 3 & 37 & 7 & 4 \\
$356$ & $52$ & $(1,0,2)$ & 1 & 0 & 2 & 3 & 89 & 13 & 4 \\
$652$ & $76$ & $(1,0,2)$ & 1 & 0 & 2 & 3 & 163 & 19 & 4 \\
$66172$ & $1636$ & $(1,0,2)$ & 1 & 0 & 2 & 3 & 16543 & 409 & 4 \\
\bottomrule
\end{tabular}
\end{table}

\begin{table}[p]
\centering
\caption[Solutions for $n=4$]{All solutions of \eqref{eqn1} for $n = 4$ and $\lambda=1,2,4$. Here $(X,Y)$ is the corresponding point on $X^2=\lambda Y^4-3^i11^j17^k$.}\label{tab3}
\small
\begin{tabular}{@{}lllrrrrrrr@{}}
\toprule
$X$ & $Y$ & $(i,j,k)$ & $a$ & $b$ & $c$ & $d$ & $x$ & $y$ & $\lambda$ \\
\midrule
$8$ & $\pm 3$ & $(0,0,1)$ & 0 & 0 & 1 & 17 & 8 & 3 & 1 \\
$32/9$ & $\pm 7/3$ & $(0,0,1)$ & 4 & 0 & 1 & 17 & 32 & 7 & 1 \\
$8$ & $\pm 5$ & $(1,1,1)$ & 1 & 1 & 1 & 561 & 8 & 5 & 1 \\
\midrule
$1$ & $\pm 1$ & $(0,0,0)$ & 0 & 0 & 0 & 1 & 1 & 1 & 2 \\
$239$ & $\pm 13$ & $(0,0,0)$ & 0 & 0 & 0 & 1 & 239 & 13 & 2 \\
$31$ & $\pm 5$ & $(0,0,2)$ & 0 & 0 & 2 & 1 & 31 & 5 & 2 \\
\midrule
$1$ & $\pm 1$ & $(1,0,0)$ & 1 & 0 & 0 & 3 & 1 & 1 & 4 \\
$7199/1089$ & $\pm 61/33$ & $(1,0,0)$ & 5 & 4 & 0 & 3 & 7199 & 61 & 4 \\
$49$ & $\pm 5$ & $(2,1,0)$ & 2 & 1 & 0 & 11 & 49 & 5 & 4 \\
$89$ & $\pm 7$ & $(2,1,1)$ & 2 & 1 & 1 & 187 & 89 & 7 & 4 \\
\bottomrule
\end{tabular}
\end{table}

\clearpage
\section{Conclusions} \label{sec:concl}
In this paper, we have completely determined the integer solutions to the Diophantine equation
\[
x^2+3^a11^b17^c=\lambda y^n,
\]
where $x,y\geq 1$, $\gcd(x,y)=1$, $a,b,c\geq 0$, $n\geq 3$ and $\lambda=2^\delta$. A quick congruence consideration modulo $8$ reduces this equation to the case $\lambda\in \{1,2, 4\}$, where the main calculations are carried out.

Our approach combined various techniques, including the theory of primitive divisors in Lehmer sequences, reduction to elliptic and quartic curves, and computational tools such as \texttt{Magma}. We divided our analysis according to the divisibility properties of the exponent $n$. Specifically:
\begin{itemize}
    \item  In the case $n=3$, we reduced the problem to determining the $S$-integral points on certain Mordell curves; for the twenty-one curves on which this computation could not be completed, we used a factorization argument combined with a $p$-adic analysis and congruences, together with one auxiliary Mordell curve.
    \item For $n=4$, the problem was reduced to quartic curves, and we identified their $S$-integral points.
    \item When $n \geq 5$ is a prime, we applied the Primitive Divisor Theorem and further reduced the problem to the tables of exceptional Lehmer pairs and to finitely many quartic curves of genus one.
\end{itemize}
Our computational results, combined with theoretical arguments, led to the complete characterization of all solutions. The complete classification is stated in Theorem~\ref{thm}, with the solutions for $n=3$ and $n=4$ detailed in Tables~\ref{tab1}--\ref{tab3}.

It would be very interesting to find the solutions of the equation when we take the parameter $\lambda$ as $p^k$ for some odd prime $p$ instead of $2^\delta$ in the equation considered in this paper; note that in this case the $2$-adic reduction of Lemma~\ref{lem:2adic} is no longer available.

\appendix
\section*{Appendix: \texttt{Magma} code}\label{app}
All computations were carried out with \texttt{Magma} V2.30-1. The following code reproduces the computations described in Section~\ref{S3}. A more complete script, which also converts every point back to a solution of \eqref{eqn1}, reports the curves on which the computation fails and compares the results with Tables~\ref{tab1}--\ref{tab3}, is available as supplementary material.

\medskip\noindent For $n=3$:
\begin{verbatim}
S := [3, 11, 17];
for lam in [1, 2, 4] do
  for i in [0..5] do for j in [0..5] do for k in [0..5] do
    E := EllipticCurve([0, -lam^2 * 3^i * 11^j * 17^k]);
    print lam, i, j, k, SIntegralPoints(E, S);
  end for; end for; end for;
end for;
\end{verbatim}

\noindent The Mordell curve arising in Case 5:
\begin{verbatim}
E := EllipticCurve([0, -8*561^4]);
r1, r2 := RankBounds(E);
print r1, r2, TorsionSubgroup(E);
\end{verbatim}

\noindent For $n=4$:
\begin{verbatim}
S := [3, 11, 17];
for lam in [1, 2, 4] do
  for i in [0..3] do for j in [0..3] do for k in [0..3] do
    print lam, i, j, k,
          SIntegralLjunggrenPoints([1, lam, 0, -3^i * 11^j * 17^k], S);
  end for; end for; end for;
end for;
\end{verbatim}

\noindent For $n=5$, $q=11$ (the eight quartic curves $\eta Y^2=5X^4-10dX^2+d^2$):
\begin{verbatim}
S := [3, 11, 17];
for eta in [1, -1, 11, -11] do
  for d in [17, 51] do
    print eta, d, SIntegralLjunggrenPoints([eta, 5, -10*d, d^2], S);
  end for;
end for;
\end{verbatim}


\end{document}